\documentclass[12pt, reqno]{amsart}
\usepackage{amsmath, amsthm, amscd, amsfonts, amssymb, graphicx, color}
\usepackage[bookmarksnumbered, colorlinks, plainpages]{hyperref}

\newtheorem{theorem}{Theorem}[section]
\newtheorem{lemma}[theorem]{Lemma}

\newtheorem{corollary}[theorem]{Corollary}
\theoremstyle{definition}
\newtheorem{definition}[theorem]{Definition}
\newtheorem{example}[theorem]{Example}

\theoremstyle{remark}
\newtheorem{remark}[theorem]{Remark}
\numberwithin{equation}{section}

\begin{document}

\title[Fixed point theorems in generalized modular metric spaces]
{Fixed point theorems in generalized modular metric spaces}
% in Modular spaces}
\author[H. Nematy]{H. Nematy}

\address{Hajar Nematy \\ Department of Mathematics and Computer
Sciences, Hakim Sabzevari University, Sabzevar, P.O. Box 397, IRAN}
\email{ \rm hajar.nematy@hsu.ac.ir}

\author[T. L. Shateri]{T. L. Shateri}

\address{Tayebe Lal Shateri \\ Department of Mathematics and Computer
Sciences, Hakim Sabzevari University, Sabzevar, P.O. Box 397, IRAN}
\email{ \rm t.shateri@hsu.ac.ir; shateri@ualberta.ac.ir}

\thanks{*The corresponding author:
t.shateri@gmail.com; t.shateri@hsu.ac.ir  (Tayebe Lal Shateri)}
 %\subjclass[2010] {Primary 54H25;
%Secondary 47H10, 54H25.}
%\keywords{Fixed point, modular space.}
 \maketitle

\begin{abstract}
In this paper, we establish fixed point results for uniformly contractive mappings on complete generalized modular metric spaces. We introduce a uniform chain condition and prove a fixed point theorem under an additional small-parameter boundedness assumption on the initial point. We then establish a second fixed point theorem under a fixed-parameter chain condition, which removes the need for this boundedness assumption. In both results, the Picard iteration converges to a unique fixed point. We also derive an explicit estimate for the convergence rate of the Picard iterates. Several examples illustrate the assumptions and applications of the main results.


\end{abstract}

\section{Introduction}
Modular spaces have a long-standing history in functional analysis. Early systematic developments of modular structures can be traced to the work of Nakano \cite{NA}, while Orlicz spaces and related function spaces provide important settings in which modular methods play a central role \cite{MA,O}. These spaces offer a useful framework for studying convergence and functional-analytic properties that may not be adequately captured by the norm structure alone. A related development is the theory of metric modulars, introduced and studied by Chistyakov \cite{VY1,VY2}. A metric modular assigns a distance-like quantity to each pair of points and a positive parameter, with a generalized triangle inequality that distributes the parameter between intermediate segments. This parameter-dependent structure provides the foundation for the generalized modular metric framework considered in this paper.

Another approach to generalizing metric spaces is to modify the classical triangle inequality by incorporating an auxiliary function. Das, Kundu, and Bag [6] developed the notion of a $\Phi$-metric space, in which an auxiliary function controls an additional term in the generalized triangle inequality. Combining this idea with the parameter-dependent structure of metric modulars leads to the notion of a generalized modular metric space, introduced in [13]. In this setting, the modular satisfies a generalized triangle inequality involving an additional term determined by $\Phi$. Appropriate assumptions on this auxiliary function are needed to control the additional term when certain modular distances tend to zero.

Fixed point theory is a fundamental part of nonlinear analysis, with applications to differential equations, integral equations, and nonlinear operator equations. One of its central results is the Banach contraction principle, which guarantees the existence and uniqueness of a fixed point for a contraction mapping on a complete metric space \cite{BAN}. Numerous extensions of this principle have been developed for generalized metric structures. In modular metric spaces, Chistyakov established foundational results concerning their structure and applications \cite{VY1,VY2}, while Abdou and Khamsi \cite{ABD} investigated fixed point results for pointwise contractions. Further contributions to fixed point theory in modular metric spaces can be found in \cite{MON}. These studies demonstrate the role of modular structures in extending classical fixed point methods beyond ordinary metric spaces.

Fixed point problems have also been studied in $\Phi$-metric spaces. Das, Kundu, and Bag \cite{DK} investigated the properties of these spaces, while Das, Som, Kalita, and Bag \cite{DAS} established best proximity point results for certain contractive mappings related to Wardowski-type contractions. Although these generalized metric structures share some features with the framework considered here, the parameter dependence of a generalized modular metric and the additional term in its generalized triangle inequality require a separate analysis.

The aim of this paper is to establish fixed point results for uniformly contractive self-mappings on complete generalized modular metric spaces. More precisely, we consider a mapping $T\to X$ satisfying
$$\omega_{\Phi,\lambda}(Tx,Ty)
\leq q,\omega_{\Phi,\lambda}(x,y),
\quad x,y\in X,\quad \lambda>0,$$
for some constant $q\in[0,1)$. Given an initial point $x_0\in X$, the associated Picard iteration is defined by
$x_{n+1}=Tx_n,\qquad n\geq 0$. 
The contraction condition implies geometric decay of the modular distances between successive iterates. However, this estimate alone does not guarantee that the Picard sequence is Cauchy. Additional control of the modular distance between the endpoints of a finite chain is therefore needed.

To address this issue, we first introduce a uniform chain condition, which bounds the modular distance between the endpoints of a finite chain in terms of the modular distances between consecutive points, evaluated at appropriately scaled parameters. Under this condition, together with completeness and a suitable boundedness assumption on the initial point, we prove a fixed point theorem for uniform contractions. The boundedness assumption controls the modular distance between the initial point and its image as the modular parameter becomes small.

We then introduce a fixed-parameter chain condition, in which the modular distances along a finite chain are evaluated at the same fixed parameter. Under this condition, we establish a second fixed point theorem that does not require the additional boundedness assumption on the initial point. In both theorems, the Picard iteration converges to a unique fixed point. Moreover, under the fixed-parameter chain condition, we obtain an explicit geometric estimate for the modular distance between the $n$-th iterate and the fixed point.

The remainder of the paper is organized as follows. Section 2 recalls the definitions and basic properties of metric modulars and generalized modular metric spaces and introduces the chain conditions used in the subsequent analysis. Section 3 studies uniform contractions and Picard iteration and establishes the first fixed point theorem. Section 4 introduces the fixed-parameter chain condition, proves the second fixed point theorem, and derives a quantitative estimate for the convergence of the Picard iterates.
%--------------------------------------------------------------------------------------
\section{Preliminaries for Fixed Point Results}
The notion of a generalized modular metric was introduced by the authors in \cite{NT}. For completeness, we recall its definition and the basic assumptions used throughout this paper.
First, we recall the definition of a metric modular on a nonempty set, for more details see \cite{VY1}.
\begin{definition}
Let $\mathcal X$ be a nonempty set. A function 
$\omega:(0,\infty)\times\mathcal X\times\mathcal X\to[0,\infty$ written as 
$(\lambda,x,y)\mapsto\omega_{\lambda}(x,y)$, is called a metric modular if for all $x,y,z\in\mathcal X$ and $\lambda,\mu>0$ satisfies the following conditions:\\
%\begin{align}\label{eq1}
$(i)\; \omega_{\lambda}(x,y)=0 \;\text{if and only if}\; x=y,$\\
$(ii)\; \omega_{\lambda}(x,y)=\omega_{\lambda}(y,x)$, for all $\lambda>0$ and $x,y\in\mathcal X$.\\
$(iii)\; \omega_{\lambda+\mu}(x,y)\leq\omega_{\lambda}(x,z)+\omega_{\mu}(y,z)$, for all $\lambda,\mu>0$ and $x,y,z\in\mathcal X$.
%\end{align}
\end{definition}
A metric modular space is an ordered pair $(\mathcal X,\omega)$, where $\mathcal X$ is a set and $\omega$ is a metric modular on $\mathcal X$.
%--------------------------------------------------------------------------------------
\begin{example}
Let $(\mathcal X,d)$ be a metric space with metric $d$ and at least two points. The following indexed objects
$\omega$ are simple examples of metric modulars on a set $\mathcal X$.
$(i)\; \omega_{\lambda}^1(x,y)=d(x,y);$\\
$(ii)\; 
\omega_{\lambda}^2(x,y)= \left\{
\begin{array}{rl}
    \infty \qquad  &  d(x,y)\geq\lambda \\
    0  \qquad  & d(x,y)<\lambda.
\end{array} \right.
$
\end{example}
%--------------------------------------------------------------------------
\begin{definition}\label{def1}\cite{NT}
Let $\mathcal X$ be a nonempty set. A generalized modular metric is a function $\omega_{\Phi}:(0,\infty)\times\mathcal X\times\mathcal X\to\mathbb [0,\infty]$ defined as $(\lambda,x,y)\mapsto\omega_{\Phi,\lambda}(x,y)$, satisfying the following properties:\\
$(\omega_1)\; \omega_{\Phi,\lambda}(x,y)=0$ if and only if $x=y$,\\
$(\omega_2)\;\omega_{\Phi,\lambda}(x,y)=\omega_{\Phi,\lambda}(y,x)$,\\
$(\omega_3)\; \omega_{\Phi,\lambda+\mu}(x,y)\leq \omega_{\Phi,\lambda}(x,z)+\omega_{\Phi,\mu}(z,y)+\Phi(x,y,z)$, for all $\lambda,\mu>0$ and $x,y,z\in\mathcal X$, 

where $\Phi:\mathcal X^3\to\mathbb R^{\geq o}$ is a function satisfying
\begin{align*}
&(\Phi_1)\; \Phi(x,y,z)=0\; \text{if}\; x=z\; \text{or}\; y=z,\\
&(\Phi_2)\; \Phi(x,y,z)=\Phi(y,x,z),\\
&(\Phi_3)\; \text{for all}\; \varepsilon>0 \;\text{there exists}\; \delta>0\; \text{such that}\; \Phi(x,y,z)<\varepsilon\; \text{whenever}\; \omega_{\Phi,\lambda}(x,z)<\delta \;\text{or}\\
&\qquad \omega_{\Phi,\lambda}(y,z)<\delta\; \text{for all}\; x,y,z\in\mathcal X, \lambda>0.
\end{align*}

The pair $(\mathcal X,\omega_{\Phi})$ is called a generalized modular metric space.
\end{definition}
%--------------------------------------------------------------------------------------
\begin{example}\label{ex2.1}\cite[Example 2.6]{NT}
Let $\mathcal X=\mathbb{R}$. For every $\lambda>0$ and
$x,y\in \mathcal X$, define
$$
w_{\Phi,\lambda}(x,y)
=
a({\lambda})
\min\{|x-y|^2,1\},
$$
where $a({\lambda})=\left(1+\frac{1}{1+\lambda}\right)$. Moreover, define $\Phi:\mathcal X^3\to\mathbb{R}^{\geq0}$
by
$$
\Phi(x,y,z)
=
4\min\{|x-z|,1\}
\min\{|y-z|,1\}.
$$
Then $w_{\Phi}$ is a
generalized modular metric on $\mathcal X$.
\end{example}
%-----------------------------------------------------------------------
From now, let $(X,\omega_\Phi)$ be a generalized modular metric space. We assume that, for every $x,y\in X$, the mapping $ \lambda\longmapsto \omega_{\Phi,\lambda}(x,y) $ is continuous on $(0,\infty)$, as assumed in the original framework. We first recall a basic property of generalized modular metrics.

\begin{lemma}\cite[Lemma 2.2]{NT}
Let $(X,\omega_\Phi)$ be a generalized modular metric space. Then, for every $x,y\in X$, the mapping $ \lambda\longmapsto\omega_{\Phi,\lambda}(x,y) $ is non-increasing on $(0,\infty)$. More precisely, if $0<\lambda_1<\lambda_2$, then $ \omega_{\Phi,\lambda_2}(x,y) \leq \omega_{\Phi,\lambda_1}(x,y)$.
\end{lemma}
%------------------------------------------------------------------------
%-----------------------------------------------------------------------
\begin{definition}\cite[Definition 3.1]{NT}
For $x\in\mathcal X$ and $r>0$ we define $w_{\Phi}$-open ball with center $x$ and radius r as:
$$B_{\Phi,\lambda}(x,r)=\{y\in\mathcal X: w_{\Phi,\lambda}(x,y)<r\}.$$
\end{definition}
 %-----------------------------------------------------------------------
\begin{theorem}\label{th3.2}\cite[Theorem 3.2]{NT}
Let $(\mathcal X,w_{\Phi})$ be a generalized modular metric space. Define
$$\tau_{w_{\Phi}}=\{U\subseteq \mathcal X: \forall x\in U  \exists\lambda>0, r>0 \;\text{such that}\; B_{\Phi,\lambda}(x,r)\subseteq U\}.$$
Then, $\tau_{w_{\Phi}}$ is a Hausdorff topology on $\mathcal X$.
\end{theorem}
%--------------------------------------------------------------------------
\begin{definition}\cite[Definition 3.10]{NT}
Let $(\mathcal X,w_{\Phi})$ be a generalized modular metric space. \\
$(i)$ A sequence $\{x_n\}_{n\geq 1}$ in $\mathcal X$ is called a $w_{\Phi}$-Cauchy sequence if, $$w_{\Phi,\lambda}(x_n,x_m)\longrightarrow 0
\quad\text{for all }\lambda>0\quad\text{as }m,n\to\infty.$$
$(ii)$ A sequence $\{x_n\}_{n\geq 1}$ in $\mathcal X$ is said to $w_{\Phi}$-converge to $x$ and we write $x_n\stackrel{w_{\Phi}}{\longrightarrow}x$ if $w_{\Phi,\lambda}(x_n,x)\to 0$ for all $\lambda>0$, as $n\to\infty$.
\end{definition}
The next condition is useful for controlling repeated applications of the generalized triangle inequality.
%------------------------------------------------------------------------------
\begin{definition} 
We say that a generalized modular metric space $(X,\omega_\Phi)$ satisfies the \emph{uniform chain condition} if, for every $\lambda>0$, there exists a constant $C_\lambda\geq1$ such that, for every $n\in\mathbb N$ and every $x_0,x_1,\ldots,x_n\in X$, $ \omega_{\Phi,\lambda}(x_0,x_n) \leq C_\lambda \sum\limits_{j=0}^{n-1} \omega_{\Phi,\lambda/n}(x_j,x_{j+1}). $ 
\end{definition}

\begin{remark} The uniform chain condition is an additional assumption and is not claimed to follow from $(\omega_1)$--$(\omega_3)$ and $(\Phi_1)$--$(\Phi_3)$ alone. Its role is to provide an appropriate estimate for a finite chain of points when the generalized triangle inequality is applied repeatedly. \end{remark}
%---------------------------------------------------------------------
We shall also use the following boundedness condition in the fixed-point argument.
\begin{definition}
Let $(X,\omega_\Phi)$ be a generalized modular metric space, let
$T:X\to X$ be a mapping, and let $x_0\in X$. We say that $x_0$
satisfies the \emph{small-parameter boundedness condition} with respect to
$T$ if, for every $\lambda>0$,
\begin{align}
\sup_{0<\mu\leq\lambda}
\omega_{\Phi,\mu}(x_0,Tx_0)
&<\infty.
\label{small_parameter_condition}
\end{align}
\end{definition}
%------------------------------------------------------------------------
%------------------------------------------------------------------------
\begin{example}
Let $\mathcal X=\mathbb{R}$ and define
$$
 w_{\Phi,\lambda}(x,y)
=
\left(1+\frac{1}{1+\lambda}\right)|x-y|,
\quad \lambda>0,
$$
and
$$
\Phi(x,y,z)
=
\frac{|x-z|}{1+|x-z|}
\frac{|y-z|}{1+|y-z|}.
$$

Since the function
$$
f(\lambda)=1+\frac{1}{1+\lambda}
$$
is decreasing on $(0,\infty)$, it is easy to see that $w_{\Phi}$ is a generalized modular metric on $\mathbb R$.

Now define $T:\mathbb R\to \mathbb R$ by
$$
T(x)=\frac{x}{2},
$$
and fix $x_0\in \mathbb R$. Then $Tx_0=\frac{x_0}{2}$. 
For every $\lambda>0$ and $0<\mu\leq\lambda$, we have
\begin{align}
 w_{\Phi,\mu}(x_0,Tx_0)
&=
\left(1+\frac{1}{1+\mu}\right)
\left|x_0-\frac{x_0}{2}\right| \notag\\
&=
\left(1+\frac{1}{1+\mu}\right)
\frac{|x_0|}{2}.
\label{example_small_parameter}
\end{align}
Therefore,
\begin{align}
\sup_{0<\mu\leq\lambda}
 w_{\Phi,\mu}(x_0,Tx_0)
&=
|x_0|
<\infty.
\label{example_small_parameter_bound}
\end{align}
Hence, $x_0$ satisfies the small-parameter boundedness condition
with respect to $T$.
\end{example}
%-----------------------------------------------------------------------
\section{Contractions and Picard Iteration}
Throughout this section, let $(\mathcal X,\omega_\Phi)$ be a generalized modular metric space. We consider the mapping $T:\mathcal X\to \mathcal X$ satisfying a contraction condition compatible with the modular structure.

\begin{definition} Let $T:\mathcal X\to \mathcal X$. We say that $T$ is a \emph{uniform $\omega_\Phi$-contraction} if there exists a constant $q\in[0,1)$ such that $\omega_{\Phi,\lambda}(Tx,Ty) \leq q\omega_{\Phi,\lambda}(x,y)$ for all $x,y\in\mathcal  X$ and every $\lambda>0$. 
\end{definition}
For a fixed $x_0\in \mathcal X$, define the Picard sequence $\{x_n\}_{n\geq 0}$ by $x_{n+1}=Tx_n$, $n=0,1,2,\ldots$.The following lemma gives the basic estimate for two consecutive elements of the Picard sequence.
%----------------------------------------------------------------------------------
\begin{lemma} 
Let $T:\mathcal X\to\mathcal  X$ be a uniform $\omega_\Phi$-contraction with constant $q\in[0,1)$. If $\{x_n\}$ is the Picard sequence generated by $x_{n+1}=Tx_n$, then for every $\lambda>0$ and every $n\geq0$, $$\omega_{\Phi,\lambda}(x_n,x_{n+1}) \leq q^n\omega_{\Phi,\lambda}(x_0,x_1).$$ 
\begin{proof} 
We proceed by induction on $n$. 
For $n=0$, the assertion is immediate. Suppose that $\omega_{\Phi,\lambda}(x_n,x_{n+1}) \leq q^n\omega_{\Phi,\lambda}(x_0,x_1)$ Since $x_{n+1}=Tx_n \quad\text{and}\quad x_{n+2}=Tx_{n+1}$, the contraction condition gives 
\begin{align*} 
\omega_{\Phi,\lambda}(x_{n+1},x_{n+2}) &= \omega_{\Phi,\lambda}(Tx_n,Tx_{n+1})\\ 
&\leq q\omega_{\Phi,\lambda}(x_n,x_{n+1})\\ 
&\leq q^{n+1}\omega_{\Phi,\lambda}(x_0,x_1). 
\end{align*}
Thus the assertion holds for $n+1$, and hence, by induction, $\omega_{\Phi,\lambda}(x_n,x_{n+1})\leq q^n\omega_{\Phi,\lambda}(x_0,x_1)$ for all $n\geq0$ and every $\lambda>0$. \end{proof}
\end{lemma}
\begin{remark} The preceding estimate shows that the modular distance between successive elements of the Picard sequence tends to zero. More precisely, for every fixed $\lambda>0$, $\omega_{\Phi,\lambda}(x_n,x_{n+1})\longrightarrow 0 \quad(n\to\infty)$. This fact alone does not imply that ${x_n}$ is $\omega_\Phi$-Cauchy. To establish the Cauchy property, an additional estimate controlling finite chains of points is required. This is the reason for introducing the uniform chain condition in the previous section. 
\end{remark}
%-----------------------------------------------------------------------
We now establish the Cauchy property of this sequence under the additional assumptions introduced above.

\begin{lemma} Suppose that $(\mathcal X,\omega_\Phi)$ satisfies the uniform chain condition. Let $T:\mathcal X\to \mathcal X$ be a uniform $\omega_\Phi$-contraction with constant $q\in[0,1)$. Let $\{x_n\}$ be the Picard sequence generated by $x_{n+1}=Tx_n$. Assume that $x_0$ satisfies the small-parameter boundedness condition. Then $\{x_n\}$ is an $\omega_\Phi$-Cauchy sequence. 
\end{lemma}

\begin{proof} Fix $\lambda>0$. By the uniform chain condition, there exists $C_\lambda\geq1$ such that, for every $m>n$, $\omega_{\Phi,\lambda}(x_n,x_m) \leq C_\lambda \sum\limits_{j=n}^{m-1} \omega_{\Phi,\lambda/(m-n)} (x_j,x_{j+1})$. 
By the estimate obtained for the Picard sequence, $\omega_{\Phi,\lambda/(m-n)}(x_j,x_{j+1}) \leq q^j \omega_{\Phi,\lambda/(m-n)}(x_0,x_1)$. Consequently, 
\begin{align*} 
\omega_{\Phi,\lambda}(x_n,x_m) &\leq C_\lambda \omega_{\Phi,\lambda/(m-n)}(x_0,x_1) \sum_{j=n}^{m-1}q^j\\ &\leq C_\lambda \omega_{\Phi,\lambda/(m-n)}(x_0,x_1) \frac{q^n}{1-q}. \end{align*}

Since $0<\frac{\lambda}{m-n}\leq\lambda$, the small-parameter boundedness condition applied to $x_0$ gives $M_\lambda:= \sup\limits_{0<\mu\leq\lambda} \omega_{\Phi,\mu}(x_0,x_1) <\infty$.  Therefore, $\omega_{\Phi,\lambda}(x_n,x_m) \leq \frac{C_\lambda M_\lambda}{1-q},q^n$.  The right-hand side tends to zero as $n\to\infty$, independently of $m>n$. Hence $\omega_{\Phi,\lambda}(x_n,x_m)\longrightarrow 0 \quad(m,n\to\infty)$. 
Since $\lambda>0$ was arbitrary, ${x_n}$ is an $\omega_\Phi$-Cauchy sequence. 
\end{proof}
%---------------------------------------------------------------------
We can now combine the preceding estimates with completeness.
\begin{theorem}\label{th3.5}
Let $(\mathcal X,\omega_\Phi)$ be an $\omega_\Phi$-complete generalized modular metric space satisfying the uniform chain condition. Assume that $$\omega_{\Phi,\lambda}(x,y)<\infty
\quad\text{for all }x,y\in \mathcal X,\; \lambda>0.$$
 Let $T:X\to X$ be a uniform $\omega_\Phi$-contraction; that is, suppose that there exists $q\in[0,1)$ such that $\omega_{\Phi,\lambda}(Tx,Ty) \leq q\omega_{\Phi,\lambda}(x,y)$ for all $x,y\in X$ and every $\lambda>0$. Assume that $x_0$ satisfies the small-parameter boundedness condition. Then $T$ has a unique fixed point $p\in \mathcal X$. Moreover, for the Picard sequence $x_{n+1}=Tx_n$, we have $x_n\longrightarrow p$ with respect to the topology $\tau_{\omega_\Phi}$. 
\end{theorem}
\begin{proof} Let $x_0\in X$ be as in the hypothesis and define $x_{n+1}=Tx_n$ for $n\geq0$. By the preceding lemma, ${x_n}$ is a $ w_\Phi$-Cauchy sequence. Since $(X, w_\Phi)$ is $w_\Phi$-complete, there exists $p\in X$ such that $x_n\longrightarrow p$ in $\tau_{ w_\Phi}$. Equivalently, $ w_{\Phi,\lambda}(x_n,p)\longrightarrow 0$ for every $\lambda>0$. 
It remains to prove that $p$ is a fixed point of $T$. Fix $\lambda>0$. Applying $( w_3)$ with $x=Tp, y=p$, and $z=Tx_n=x_{n+1}$, and with both parameters equal to $\lambda/2$, we obtain 
\begin{align*} 
 w_{\Phi,\lambda}(Tp,p)\leq  w_{\Phi,\lambda/2}(Tp,Tx_n) +  w_{\Phi,\lambda/2}(Tx_n,p)+\Phi(Tp,p,Tx_n).
\end{align*}
By the contraction condition, $ w_{\Phi,\lambda/2}(Tp,Tx_n) \leq q, w_{\Phi,\lambda/2}(p,x_n)$. 
Since $x_n\to p$, so $ w_{\Phi,\lambda/2}(p,x_n)\longrightarrow0$. Moreover, $x_{n+1}=Tx_n\to p$, implies that 
$$ w_{\Phi,\lambda/2}(Tx_n,p)  w_{\Phi,\lambda/2}(x_{n+1},p) \longrightarrow 0.$$ 

Finally, by $(\Phi_3)$ since $$w_{\Phi,\lambda/2}(p,Tx_n) w_{\Phi,\lambda/2}(p,x_{n+1}) \longrightarrow 0,$$ we have $\Phi(Tp,p,Tx_n)\longrightarrow 0$. Consequently, $ w_{\Phi,\lambda}(Tp,p)=0$. Since $\lambda>0$ was arbitrary, $( w_1)$ implies $Tp=p$. Thus $p$ is a fixed point of $T$.

To prove uniqueness, suppose that $p,q\in \mathcal X$ are two fixed points of $T$. Then, for every $\lambda>0$,
\begin{align*} 
 w_{\Phi,\lambda}(p,q)=  w_{\Phi,\lambda}(Tp,Tq)\leq q w_{\Phi,\lambda}(p,q). 
\end{align*}
Since $0\leq q<1$, it follows that $$(1-q) w_{\Phi,\lambda}(p,q)\leq 0.$$ Because $ w_{\Phi,\lambda}(p,q)\geq 0$, we obtain $ w_{\Phi,\lambda}(p,q)=0$, and hence $p=q$.  This completes the proof. 
\end{proof}
We provide an example to illustrate the applicability of
Theorem \ref{th3.5} by verifying its assumptions for a uniformly
contractive mapping on a complete generalized modular metric space.
%-------------------------------------------------------------------------------
\begin{example}
Let $\mathcal X=\mathbb{R}$ and define
\[
h(t)=\frac{t^2}{1+t},\qquad t\geq 0.
\]
For every $\lambda>0$, let
\[
\omega_{\Phi,\lambda}(x,y)
=|x-y|+\frac14 h(|x-y|),
\quad x,y\in X,
\]
and define
\[
\Phi(x,y,z)
=\frac{|x-z|}{1+|x-z|}
 \frac{|y-z|}{1+|y-z|}.
\]
Consider the mapping $T:\mathbb{R}\to \mathbb{R}$ defined by
\[
T(x)=\frac{x}{2}.
\]

We show that the assumptions of Theorem \ref{th3.5} are satisfied.

%Clearly, $\omega_{\Phi,\lambda}(x,y)\geq 0$,
%$\omega_{\Phi,\lambda}(x,y)=0$ if and only if $x=y$, and
%$\omega_{\Phi,\lambda}(x,y)=\omega_{\Phi,\lambda}(y,x)$.
%Moreover, $\omega_{\Phi,\lambda}(x,y)$ is independent of
%$\lambda$, and hence is continuous and non-increasing with
%respect to $\lambda$.

%The function $\Phi$ is nonnegative, symmetric in its first
%two variables, and vanishes whenever $x=z$ or $y=z$.
%To verify the generalized triangle inequality, put
%$a=|x-z|$ and $b=|z-y|$. We have \[h(a+b)-h(a)-h(b)=\frac{ab(a+b+2)}
%{(1+a)(1+b)(1+a+b)}\leq \frac{2ab}{(1+a)(1+b)}.\]
Since $h$ is increasing, it is easy to see that $w_{\Phi}$ is a generalized modular metric. 

%it follows that
%\[\begin{aligned} \omega_{\Phi,\lambda+\mu}(x,y)&\leq a+b+\frac14h(a)+\frac14h(b)+\frac12\Phi(x,y,z)\\&\leq \omega_{\Phi,\lambda}(x,z)
%+\omega_{\Phi,\mu}(z,y)+\Phi(x,y,z).\end{aligned}\]
%Furthermore, $\Phi(x,y,z)\leq |x-z|$. Thus, for every
%$\varepsilon>0$, choosing $\delta=\varepsilon$ ensures that
%$\omega_{\Phi,\lambda}(x,z)<\delta$ implies
%$\Phi(x,y,z)<\varepsilon$. The same argument applies when
%$\omega_{\Phi,\lambda}(y,z)<\delta$. Therefore,
%$\omega_{\Phi,\lambda}$ is a generalized modular metric.

We next verify the uniform chain condition. For any
$x_0,\ldots,x_n\in X$, let
\[
S=\sum_{j=0}^{n-1}|x_j-x_{j+1}|.
\]
Since $h(t)\leq t$ for all $t\geq0$, we obtain
\[
\begin{aligned}
\omega_{\Phi,\lambda}(x_0,x_n)
&\leq \frac54|x_0-x_n|\\
&\leq \frac54 S\\
&\leq \frac54
\sum_{j=0}^{n-1}
\omega_{\Phi,\lambda/n}(x_j,x_{j+1}).
\end{aligned}
\]
Hence, the uniform chain condition holds with $C_\lambda=5/4$.

Also,
\[
|x-y|\leq\omega_{\Phi,\lambda}(x,y)
\leq\frac54|x-y|,
\]
so the induced modular convergence and Cauchy property are
equivalent to their usual metric counterparts. Consequently,
$(X,\omega_\Phi)$ is complete.

For all $x,y\in X$, using $h(t/2)\leq h(t)/2$, we get
\[
\begin{aligned}
\omega_{\Phi,\lambda}(Tx,Ty)
&=\frac{|x-y|}{2}
+\frac14h\left(\frac{|x-y|}{2}\right)\\
&\leq \frac12\omega_{\Phi,\lambda}(x,y).
\end{aligned}
\]
Thus, $T$ is a uniform contraction with constant $q=1/2$.

Finally, for any initial point $x_0\in X$ and every
$\lambda>0$,
\[
\sup_{0<\mu\leq\lambda}
\omega_{\Phi,\mu}(x_0,Tx_0)
=\frac{|x_0|}{2}+\frac14h\left(\frac{|x_0|}{2}\right)
<\infty.
\]
Therefore, the boundedness condition on the initial point
is satisfied. By Theorem \ref{th3.5}, $T$ has a unique fixed point
$p=0$, and the Picard iterates converge to $0$.
\end{example}
We obtain the following result directly. 
%-----------------------------------------------------------------------------
\begin{corollary} Under the assumptions of the preceding theorem, for every $x_0\in \mathcal X$ satisfying the small-parameter boundedness condition for every $\lambda>0$, the Picard iteration $x_{n+1}=Tx_n$ converges to the unique fixed point of $T$. 
\end{corollary}
%-----------------------------------------------------------------------
\section{An Improved Chain Condition}

The additional boundedness condition used in the preceding fixed point theorem can be avoided if the chain condition is formulated directly at a fixed modular parameter.

\begin{definition}\label{def4.1} 
Let $(\mathcal X, w_\Phi)$ be a generalized modular metric space. We say that $(\mathcal X, w_\Phi)$ satisfies the  fixed-parameter chain condition if, for every $\lambda>0$, there exists a constant $C_\lambda\geq1$ such that, for every $n\in\mathbb N$ and every $x_0,x_1,\ldots,x_n\in \mathcal X$, $$w_{\Phi,\lambda}(x_0,x_n) \leq C_\lambda \sum\limits_{j=0}^{n-1}  w_{\Phi,\lambda}(x_j,x_{j+1}).$$ 
\end{definition}
%----------------------------------------------------------------------------
\begin{remark} The fixed-parameter chain condition is an additional assumption. In general, it does not follow from $( w_1)$--$( w_3)$ and $(\Phi_1)$--$(\Phi_3)$, because the generalized triangle inequality involves different modular parameters and the additional term $\Phi(x,y,z)$.
\end{remark}
The following result shows that this condition is sufficient to obtain the Cauchy property of Picard iterations without imposing any small-parameter boundedness assumption.
%-----------------------------------------------------------------------
\begin{lemma} Let $(\mathcal X, w_\Phi)$ satisfy the fixed-parameter chain condition. Let $T:X\to X$ be a uniform $ w_\Phi$-contraction with constant $q\in[0,1)$, and let $x_{n+1}=Tx_n$, for $n\geq 0$. Then, for every $\lambda>0$, $ w_{\Phi,\lambda}(x_n,x_m) \longrightarrow 0 \quad\text{as }m,n\to\infty$. Consequently, $\{x_n\}$ is an $ w_\Phi$-Cauchy sequence. 
\end{lemma}
\begin{proof} Fix $\lambda>0$. By the fixed-parameter chain condition, there exists $C_\lambda\geq1$ such that, for every $m>n$, $ w_{\Phi,\lambda}(x_n,x_m) \leq C_\lambda \sum\limits_{j=n}^{m-1}  w_{\Phi,\lambda}(x_j,x_{j+1})$. 
By the Picard estimate, $ w_{\Phi,\lambda}(x_j,x_{j+1}) \leq q^j w_{\Phi,\lambda}(x_0,x_1)$. Hence 
\begin{align*} 
 w_{\Phi,\lambda}(x_n,x_m) &\leq C_\lambda  w_{\Phi,\lambda}(x_0,x_1) \sum_{j=n}^{m-1}q^j\\ &\leq C_\lambda  w_{\Phi,\lambda}(x_0,x_1) \sum_{j=n}^{\infty}q^j\\ &= \frac{C_\lambda}{1-q} q^n w_{\Phi,\lambda}(x_0,x_1). \end{align*}
 Since $0\leq q<1$, $q^n\longrightarrow 0$. Therefore, $ w_{\Phi,\lambda}(x_n,x_m)\longrightarrow 0 \quad(m,n\to\infty)$. Since $\lambda>0$ was arbitrary, ${x_n}$ is an $ w_\Phi$-Cauchy sequence. 
 \end{proof}
%--------------------------------------------------------------------------
\begin{theorem}\label{th4.4}
Let $(\mathcal X,\omega_{\Phi})$ be an $\omega_{\Phi}$-complete
generalized modular metric space satisfying the fixed-parameter
chain condition. Assume that
\[
\omega_{\Phi,\lambda}(x,y)<\infty
\]
for all $x,y\in \mathcal X$ and $\lambda>0$.
Let $T:\mathcal X\to \mathcal X$ be a uniform $\omega_{\Phi}$-contraction. Then $T$ has a unique fixed point $p\in \mathcal X$.
Moreover, for every $x_0\in \mathcal X$, the Picard sequence
defined by
\[
x_{n+1}=Tx_n,\quad (n\geq 0),
\]
converges to $p$ in the modular sense; that is,
\[
\lim_{n\to\infty}
\omega_{\Phi,\lambda}(x_n,p)=0
\]
for every $\lambda>0$.
\end{theorem}

\begin{proof}
Fix $x_0\in \mathcal X$ and define $x_{n+1}=Tx_n$.
By the contraction condition, induction gives
\[
\omega_{\Phi,\lambda}(x_n,x_{n+1})
\leq q^n\omega_{\Phi,\lambda}(x_0,x_1)
\]
for every $n\geq 0$ and $\lambda>0$.

Since the space satisfies the fixed-parameter chain
condition, for $m>n$ we have
\[
\begin{aligned}
\omega_{\Phi,\lambda}(x_n,x_m)
&\leq C_{\lambda}
\sum_{j=n}^{m-1}
\omega_{\Phi,\lambda}(x_j,x_{j+1})\\
&\leq C_{\lambda}\omega_{\Phi,\lambda}(x_0,x_1)
\sum_{j=n}^{m-1}q^j\\
&\leq
\frac{C_{\lambda}}{1-q}\,
q^n\omega_{\Phi,\lambda}(x_0,x_1).
\end{aligned}
\]
As $n\to\infty$, the last expression tends to zero,
independently of $m>n$. Hence $\{x_n\}$ is
$\omega_{\Phi}$-Cauchy.

By completeness, there exists $p\in X$ such that
\[
\lim_{n\to\infty}
\omega_{\Phi,\lambda}(x_n,p)=0
\]
for every $\lambda>0$.

We next show that $Tp=p$. Fix $\lambda>0$.
Using $(\omega_3)$ with the intermediate point
$x_{n+1}=Tx_n$, we obtain
\[
\begin{aligned}
\omega_{\Phi,\lambda}(Tp,p)
&\leq
\omega_{\Phi,\lambda/2}(Tp,x_{n+1})\\
&\quad+
\omega_{\Phi,\lambda/2}(x_{n+1},p)
+\Phi(Tp,p,x_{n+1}).
\end{aligned}
\]
By the contraction condition,
\[
\begin{aligned}
\omega_{\Phi,\lambda/2}(Tp,x_{n+1})
&=\omega_{\Phi,\lambda/2}(Tp,Tx_n)\\
&\leq q\,\omega_{\Phi,\lambda/2}(p,x_n)
\longrightarrow 0.
\end{aligned}
\]
Also,
\[
\omega_{\Phi,\lambda/2}(x_{n+1},p)
\longrightarrow 0.
\]
Finally, condition $(\Phi_3)$ implies
\[
\Phi(Tp,p,x_{n+1})\longrightarrow 0,
\]
because
$\omega_{\Phi,\lambda/2}(p,x_{n+1})\to 0$.
Therefore,
\[
\omega_{\Phi,\lambda}(Tp,p)=0.
\]
By $(\omega_1)$, we conclude that $Tp=p$.

To prove uniqueness, let $p$ and $r$ be fixed points
of $T$. Then, for every $\lambda>0$,
\[
\begin{aligned}
\omega_{\Phi,\lambda}(p,r)
&=\omega_{\Phi,\lambda}(Tp,Tr)\\
&\leq q\,\omega_{\Phi,\lambda}(p,r).
\end{aligned}
\]
Since $q<1$, it follows that
$\omega_{\Phi,\lambda}(p,r)=0$. Thus by
$(\omega_1)$, $p=r$. This completes the proof.
\end{proof}
The following example illustrates that the small-parameter boundedness condition on the initial point required in Theorem \ref{th3.5} is not necessary under the assumptions of Theorem \ref{th4.4}.
%\begin{remark}
%The following examples illustrate the applicability of Theorem \ref{th4.4} under different settings. The first example considers the special
%case $\Phi=0$ and shows that the boundedness condition imposed on the initial point in Theorem \ref{th3.5} may fail, even though the assumptions
%of Theorem \ref{th4.4} are satisfied. The second example considers a nontrivial auxiliary function $\Phi\neq 0$ and aims to illustrate the applicability of the theorem in a more general setting.
%\end{remark}
%----------------------------------------------------------------------------
\begin{example}
Let $\mathcal X=\mathbb{R}$ and let $d(x,y)=|x-y|$. Define
\[
\omega_{\Phi,\lambda}(x,y)=\frac{|x-y|}{\lambda},
\qquad \lambda>0,
\]
and
\[
\Phi(x,y,z)
=
\frac{|x-z|}{1+|x-z|}
\frac{|y-z|}{1+|y-z|}.
\]
Then $\Phi$ is nonnegative and is strictly positive whenever
$x\neq z$ and $y\neq z$.

Then $(X,\omega_\Phi)$ is a
generalized modular metric space. 
%Clearly, \[\omega_{\Phi,\lambda}(x,y)=0
%\quad\Longleftrightarrow\quad x=y,\] and
%\[\omega_{\Phi,\lambda}(x,y)=\omega_{\Phi,\lambda}(y,x).\]
%Moreover, for all $\lambda,\mu>0$ and $x,y,z\in X$,
%the usual triangle inequality yields
%\[
%\begin{aligned}
%omega_{\Phi,\lambda+\mu}(x,y)
%&=\frac{|x-y|}{\lambda+\mu}\\
%&\leq \frac{|x-z|+|z-y|}{\lambda+\mu}\\
%&\leq \frac{|x-z|}{\lambda}
%       +\frac{|z-y|}{\mu}\\
%&\leq \omega_{\Phi,\lambda}(x,z)
%       +\omega_{\Phi,\mu}(z,y)
%       +\Phi(x,y,z).
%\end{aligned}
%\]
%The function $\Phi$ is symmetric in its first two
%variables and vanishes whenever $x=z$ or $y=z$.
%Furthermore, since
%\[
%0\leq \Phi(x,y,z)
%\leq \frac{|x-z|}{1+|x-z|}
%\leq |x-z|,
%\]
%the condition $(\Phi_3)$ follows by taking
%$\delta=\varepsilon$. The same argument applies when
%$\omega_{\Phi,\lambda}(y,z)<\delta$.
%Thus, all the required axioms are satisfied.

The space is complete because its modular convergence
and modular Cauchy property are equivalent to those
induced by the usual metric on $\mathbb{R}$.

Next, define $T:\mathcal X\to \mathcal X$ by
\[
T(x)=\frac{x}{2}.
\]
For every $x,y\in \mathcal X$ and $\lambda>0$, we have
\[
\omega_{\Phi,\lambda}(Tx,Ty)
=\frac12\omega_{\Phi,\lambda}(x,y).
\]
Hence, $T$ is a uniform contraction with constant
$q=\frac12$, and its unique fixed point is $p=0$.

Choose $x_0=1$. Then $Tx_0=\frac12$, and for every
$\mu>0$,
\[
\omega_{\Phi,\mu}(x_0,Tx_0)=\frac{1}{2\mu}.
\]
Consequently, for every $\lambda>0$,
\[
\sup_{0<\mu\leq\lambda}
\omega_{\Phi,\mu}(x_0,Tx_0)
=
\sup_{0<\mu\leq\lambda}\frac{1}{2\mu}
=\infty.
\]
Therefore, the small-parameter boundedness condition
on the initial point required in Theorem \ref{th3.5} fails.

On the other hand, the fixed-parameter chain condition
holds with $C_\lambda=1$, since
\[
\begin{aligned}
\omega_{\Phi,\lambda}(x_0,x_n)
&=\frac{|x_0-x_n|}{\lambda}\\
&\leq \sum_{j=0}^{n-1}
\frac{|x_j-x_{j+1}|}{\lambda}\\
&=\sum_{j=0}^{n-1}
\omega_{\Phi,\lambda}(x_j,x_{j+1}).
\end{aligned}
\]
Thus, Theorem \ref{th4.4} applies, and the Picard iterates satisfy
\[
x_n=T^n x_0=\frac{1}{2^n}\longrightarrow 0=p.
\]
This example illustrates that the small-parameter
boundedness assumption on the initial point can be
dispensed with under the fixed-parameter chain condition.
\end{example}
%-------------------------------------------------------------------------------
\begin{example}
Let $\mathcal X=\mathbb{R}$ and define
$$h(t)=\frac{t^2}{1+t}, \quad t\geq 0.$$
For every $\lambda>0$ and $x,y,z\in X$, set
\[
\omega_{\Phi,\lambda}(x,y)
=\frac{|x-y|}{\lambda}
+\frac14 h(|x-y|)
\]
and
\[
\Phi(x,y,z)
=
\frac{|x-z|}{1+|x-z|}
\frac{|y-z|}{1+|y-z|}.
\]
We show that this construction provides a nontrivial
example of a generalized modular metric space for which
Theorem \ref{th4.4} applies, although the small-parameter
boundedness condition on the initial point fails.

%Clearly, $\omega_{\Phi,\lambda}(x,y)=0$ if and only if
%$x=y$, and $\omega_{\Phi,\lambda}(x,y)
%=\omega_{\Phi,\lambda}(y,x)$.
Then $w_{\Phi}$ is a generalized modular metric. 
To verify the generalized triangle inequality, put
$a=|x-z|$ and $b=|z-y|$. Since $h$ is increasing and
\[
h(a+b)\leq h(a)+h(b)
+2\frac{ab}{(1+a)(1+b)},
\]
we obtain
\[
\begin{aligned}
 w_{\Phi,\lambda+\mu}(x,y)
&=\frac{|x-y|}{\lambda+\mu}
  +\frac14 h(|x-y|)\\
&\leq \frac{a}{\lambda}+\frac{b}{\mu}
  +\frac14 h(a)+\frac14 h(b)
  +\frac12\frac{ab}{(1+a)(1+b)}\\
&\leq  w_{\Phi,\lambda}(x,z)
  + w_{\Phi,\mu}(z,y)+\Phi(x,y,z).
\end{aligned}
\]
Here we used the usual triangle inequality and the
elementary estimate
\[
\frac{|x-y|}{\lambda+\mu}
\leq \frac{|x-z|}{\lambda}
+\frac{|z-y|}{\mu}.
\]

The function $\Phi$ is nonnegative, symmetric in its
first two variables, and vanishes whenever $x=z$ or
$y=z$. Moreover,
\[
0\leq \Phi(x,y,z)\leq |x-z|.
\]
Since
\[
 w_{\Phi,\lambda}(x,z)
\geq \frac14 h(|x-z|),
\]
and $h$ is increasing with $h(0)=0$, condition
$(\Phi_3)$ follows. Indeed, given $\varepsilon>0$,
choose
\[
\delta=\frac{\varepsilon^2}{4(1+\varepsilon)}.
\]
If $ w_{\Phi,\lambda}(x,z)<\delta$, then
$h(|x-z|)<h(\varepsilon)$, so $|x-z|<\varepsilon$.
Consequently, $\Phi(x,y,z)<\varepsilon$. The other
case is analogous.

We next verify completeness. Since
\[
 w_{\Phi,\lambda}(x,y)\geq
\frac{|x-y|}{\lambda}
\]
and
\[
 w_{\Phi,\lambda}(x,y)
\leq \left(\frac1\lambda+\frac14\right)|x-y|,
\]
modular convergence and the modular Cauchy property
are equivalent to the corresponding notions for the
usual metric on $\mathbb{R}$. Hence the space is
complete.

Now define $T:\mathbb{R}\to \mathbb{R}$ by
\[
T(x)=\frac{x}{2}.
\]
For every $t\geq0$, one has
\[
h(t/2)\leq \frac12h(t).
\]
Therefore, for all $x,y\in \mathbb{R}$ and $\lambda>0$,
\[
\begin{aligned}
 w_{\Phi,\lambda}(Tx,Ty)
&=\frac{|x-y|}{2\lambda}
+\frac14 h\left(\frac{|x-y|}{2}\right)\\
&\leq \frac12 w_{\Phi,\lambda}(x,y).
\end{aligned}
\]
Thus, $T$ is a uniform contraction with constant
$q=\frac12$, and its unique fixed point is $p=0$.

Take $x_0=1$. Then $Tx_0=\frac12$, and
\[
 w_{\Phi,\mu}(x_0,Tx_0)
=\frac{1}{2\mu}+\frac{1}{24}.
\]
Consequently, for every $\lambda>0$, $\sup_{0<\mu\leq\lambda}
 w_{\Phi,\mu}(x_0,Tx_0)=\infty$. Hence the small-parameter boundedness condition required in Theorem \ref{th3.5} is not satisfied.

Nevertheless, the fixed-parameter chain condition
holds. Indeed, writing
\[
S=\sum_{j=0}^{n-1}|x_j-x_{j+1}|,
\]
we have
\[
\begin{aligned}
 w_{\Phi,\lambda}(x_0,x_n)
&\leq \frac{S}{\lambda}+\frac14 S\\
&=\left(1+\frac{\lambda}{4}\right)\frac{S}{\lambda}\\
&\leq \left(1+\frac{\lambda}{4}\right)
\sum_{j=0}^{n-1}
 w_{\Phi,\lambda}(x_j,x_{j+1}).
\end{aligned}
\]
Thus the fixed-parameter chain condition holds with
\[
C_\lambda=1+\frac{\lambda}{4}.
\]

All the hypotheses of Theorem~4.4 are therefore
satisfied, and the Picard iterates converge to the
unique fixed point:
\[
x_n=T^n x_0=2^{-n}\longrightarrow 0.
\]
\end{example}
This example demonstrates that the small-parameter
boundedness condition on the initial point can be
dispensed with under the fixed-parameter chain
condition, even when the auxiliary function $\Phi$
is nonzero and the modular contains a nonlinear term.
The following result follows from the previous theorem.
%-------------------------------------------------------------------
\begin{corollary}
Let $(\mathcal X, w_\Phi)$ satisfy the assumptions of Theorem \ref{th4.4}, and let $p$ be the unique fixed point of $T$. Then, for every $x_0\in \mathcal X$, the Picard sequence $\{x_n\}_{n\geq 0}$,  satisfies 
$$w_{\Phi,\lambda}(x_n,p) \leq \frac{C_\lambda}{1-q}q^n  w_{\Phi,\lambda}(x_0,x_1),$$ 
for every $\lambda>0$ and every integer $n\geq 0$, where $q\in[0,1)$ is the contraction constant and $C_\lambda$ is the constant appearing in the fixed-parameter chain condition.
\end{corollary}
\begin{proof}
Let $\lambda>0$ and $n\geq 0$. By the contraction condition and induction, we obtain $$  w_{\Phi,\lambda}(x_j,x_{j+1}) \leq q^j w_{\Phi,\lambda}(x_0,x_1) $$ for every $j\geq 0$.
For any integer $N>n$, applying the fixed-parameter chain condition to the finite chain $\{x_n,x_{n+1},\ldots,x_N,p\}$, we get 
\begin{align*} 
 w_{\Phi,\lambda}(x_n,p) &\leq C_\lambda\left( \sum_{j=n}^{N-1}  w_{\Phi,\lambda}(x_j,x_{j+1}) + w_{\Phi,\lambda}(x_N,p) \right)\\ &\leq C_\lambda\left(  w_{\Phi,\lambda}(x_0,x_1) \sum_{j=n}^{N-1}q^j + w_{\Phi,\lambda}(x_N,p) \right). 
\end{align*}
By Theorem \ref{th4.4}, $x_N$ converges to $p$. Hence, $$ \lim_{N\to\infty} w_{\Phi,\lambda}(x_N,p)=0. $$
Moreover, since $0\leq q<1$, $$ \sum_{j=n}^{\infty}q^j=\frac{q^n}{1-q}. $$
Letting $N\to\infty$ in the preceding inequality, we conclude that $$  w_{\Phi,\lambda}(x_n,p) \leq \frac{C_\lambda}{1-q},q^n  w_{\Phi,\lambda}(x_0,x_1). $$
This completes the proof. 

\end{proof}
%---------------------------------------------------------------------
{\bf Declarations.}\\
Funding: not applicable.\\
Data Availability Statement: not applicable.\\
Conflict of Interest: not applicable.
%-----------------------------------------------------------------------

\end{document}